\documentclass[11pt,reqno]{amsart}
\usepackage[T1]{fontenc}
\usepackage{lmodern,mathtools,amssymb,booktabs}
\usepackage[expansion=false]{microtype}
\usepackage[a4paper,textwidth=15.25cm,textheight=24.3cm,centering]{geometry}
\usepackage{xcolor}
\definecolor{ink}{RGB}{17,64,91}
\usepackage[colorlinks,allcolors=ink,breaklinks=true]{hyperref}
\usepackage{xurl}
\newcommand{\Q}{\mathbb Q}
\newcommand{\F}{\mathbb F}
\newcommand{\Z}{\mathbb Z}
\newcommand{\dd}{\mathrm d}
\newcommand{\ord}{\operatorname{ord}}
\newtheorem{theorem}{Theorem}
\newtheorem{corollary}[theorem]{Corollary}
\newtheorem{lemma}[theorem]{Lemma}
\title[The minimum degree of a point of period five]{The minimum degree of a point of period five\\
 for a quadratic polynomial over the rationals}
\author{Chatchawan Panraksa}
\address{Applied Mathematics Program, Mahidol University International College,
Salaya, Nakhon Pathom 73170, Thailand}
\email{chatchawan.pan@mahidol.ac.th}
\thanks{ORCID \href{https://orcid.org/0000-0003-0692-5453}{0000-0003-0692-5453}}
\date{}
\begin{document}
\raggedbottom
\begin{abstract}
A point that first returns to itself after five iterations of a
quadratic polynomial over the rationals has degree at least five.
For $z^2+c$ with rational $c$, equality holds precisely at the fifteen
points on the three known cycles for $c=-2,-16/9,-64/9$.
This proves the conjecture of Wang and Zhang on quadratic fields.
The obstruction in degrees two, three and four comes from pairs
and triples of cycles with the same parameter. On the genus-two
curve parametrizing cycles, we choose a coordinate at each pole of the parameter function.
For points with the same parameter the coordinates then agree up
to sign. This allows us to determine the first nonzero term of a
sum of $p$-adic integrals. We also show that for each quadratic
polynomial over the rationals, the primes $p$ at which it has no
point of exact period five over the $p$-adic numbers have natural
density at least one third.
\end{abstract}
\maketitle
\vspace*{-1.5\baselineskip}

\section{Introduction}

For a quadratic polynomial $f\in\Q[z]$, how long can a cycle in
$\Q$ be? Its length is the \emph{exact period} of each of its
points, the number of iterations until the point first returns to
itself. For each $N\in\{1,2,3\}$ there are infinitely many $c\in\Q$
for which $z\mapsto z^2+c$ has a rational cycle of length $N$
\cite[Theorem~1]{Poonen}. Morton \cite[Theorem~4]{Morton} ruled out
length four, and Flynn, Poonen and Schaefer \cite[Theorem~1]{FPS}
ruled out length five. Stoll \cite[Theorem~7]{Stoll} excluded length
six under the rank part of the Birch and Swinnerton-Dyer conjecture
for the Jacobian of a genus-four curve, assuming also that its
$L$-function extends to an entire function and satisfies the standard
functional equation. Flynn, Poonen and Schaefer conjectured that
every rational cycle has length at most three
\cite[Conjecture~2]{FPS}. See also \cite[Conjecture~2]{Poonen}.

Yet every quadratic $f\in\Q[z]$ has thirty points of exact period
five in $\overline{\Q}$ (Section~\ref{sec:curve}). If $z$ is one of
them, each point on its cycle generates the same field $\Q(z)$,
since each is an iterate of any other. We ask for the least degree
$[\Q(z):\Q]$ that occurs as $f$ and $z$ vary. Wang and Zhang \cite[Conjecture~1.4]{WZ} conjectured that for
$z^2+c$ with $c\in\Q$ no quadratic field contains a point of exact
period five. We prove that the minimum degree is five.

The polynomial $z^2-2$ attains this minimum. For a primitive eleventh
root of unity $\zeta$, put $z=\zeta+\zeta^{-1}$. Iterating
$z\mapsto z^2-2$ amounts to squaring $\zeta$ at each step.
Since $2^5\equiv-1\pmod{11}$ and $2\not\equiv\pm1\pmod{11}$,
the first return occurs after five steps. The point $z$ generates
the real subfield of $\Q(\zeta)$, of degree five.

Every $az^2+bz+e\in\Q[z]$ with $a\ne0$ is conjugate by
$z\mapsto az+b/2$ to $f_c(z)=z^2+c$, where $c=ae+b/2-b^2/4$.
This change of coordinates preserves both exact periods and fields of
definition. We call a cycle \emph{Galois-stable} if every automorphism
of $\overline{\Q}$ over $\Q$ preserves it as a set.

Our main theorem determines the minimum degree of a point of exact
period five and characterizes all cases of equality.

\begin{theorem}\label{thm:main}
For $c\in\Q$, every point $z\in\overline{\Q}$ of exact period five
under $f_c(z)=z^2+c$ satisfies
\[
                         [\Q(z):\Q]\ge5.
\]
Equality holds precisely for the points of the unique Galois-stable
five-cycle at each of
\[
                        c=-2,\quad -16/9,\quad -64/9.
\]
\end{theorem}

The equality cases follow from Flynn, Poonen and Schaefer
\cite[Theorem~6 and the discussion of Table~2]{FPS}. See also
Krumm's factorizations \cite[Table~1]{K}.
Our task is to exclude degrees two, three and four. The quadratic
case settles the conjecture of Wang and Zhang, restated by Zhang \cite[Conjecture~1.7(a)]{Z}.

\subsection*{The common parameter}
Suppose a quadratic field contains a point of period five. If the
nontrivial automorphism of the field preserves its cycle, it acts
on that cycle by a rotation. A nonidentity rotation has order five, so conjugation
must fix every point of the cycle. A point of degree two would
therefore lie on a cycle disjoint from its conjugate.

There are six cycles for each rational $c$. On forgetting the
starting point, each cycle gives a point on a curve $C$ of genus
two, and a function $\pi$ on $C$ records the parameter $c$. The
two conjugate cycles give two distinct points of $C$ with the
same value of $\pi$. Their sum is a rational
divisor, that is, a formal sum of points preserved by Galois,
including multiplicities. More generally, if two distinct conjugates lay on the same
cycle, a Galois automorphism carrying one to the other would act
on it by a nonidentity rotation. Its powers would give at least
five conjugates. A cubic point therefore gives three distinct
cycles and a quartic point four. In the latter case Galois also
preserves the pair of remaining cycles.

The Jacobian of $C$, whose points represent divisor classes of
degree zero, has infinite cyclic group of rational points
\cite[Theorem~3]{FPS}. We use this fact twice. First, a comparison
of divisor classes at $5$ and $23$ rules out the one residue class
left by a factorization argument in degree two. We can then work
near the poles of $\pi$, at $23$ for pairs and at $17$ for triples.

The second use is local. Subtracting one pole for each nearby
point, with repetitions, gives a rational class. We compute its
$p$-adic logarithm by integrating two regular differentials from
each pole to the corresponding point and adding the vectors.
By additivity, all such logarithms lie on one line. To see why the common parameter matters, choose a
coordinate $q$ near each pole with $q^2=-1/\pi$. Its values agree
up to sign. Two distinct points near the same pole have opposite
signs, so their linear terms cancel. For such a pair we must examine
the quadratic term. If there is a third point, it still contributes
a linear term. At distinct poles we compare the signed sums of the
linear terms. In each case the first surviving term is incompatible
with the line.

\subsection*{Earlier results}
Wang and Zhang \cite[Proposition~1.5]{WZ} proved that only finitely many rational
parameters could admit a quadratic point of period five. See also
\cite[Corollary~1.8 and Remark~1.10]{Z}. Krumm
\cite[Theorem~1.4]{KF} proved that outside a finite set the
Galois group on the points of period five is as large as commutation
with $f_c$ permits.

Wang and Zhang \cite[\S5]{WZ} used the equality of the parameters
of two conjugate cycles to obtain a curve of genus eleven.
Krumm \cite[\S4.3]{K} considered the polynomial of degree six
whose roots are the sums of the points in each cycle, counted
with multiplicity. A quadratic factor leads to a curve of genus
eleven. Krumm observed that the Jacobian of $C$ occurs up to isogeny
as a factor of the Jacobian of the smooth model of this curve.
He proposed using the rank of this factor in a Chabauty argument
and referred to work in preparation with Doyle and Wetherell
\cite[discussion after Lemma~4.13 and reference~7]{K}.

For rational $c$ of odd denominator, good reduction at $2$ already
excludes all three degrees. See Rajagopal and Zhang
\cite[Theorem~5 and Corollaries~3.1 and~3.3]{RZ}.
Indeed, at a prime above $2$ of residue degree $r$, periodic
points are integral by growth of the absolute value outside the unit
disc. Reduction is injective on a cycle, since two distinct points
with the same reduction move strictly closer under $f_c$ by
$f_c(x)-f_c(y)=(x-y)(x+y)$. On the residue field the $r$th iterate
is a translation and its square is the identity. A period of five
would divide $2r$, impossible for $r\le4$. The remaining problem
is therefore to handle even denominators.

One can also vary $c$ in the field of the periodic point. The curve
of five-cycles with a distinguished starting point has only finitely
many quadratic points by Doyle and Krumm
\cite[Proposition~4.5]{DK}, and only finitely many cubic points by
Doyle and Galarraga \cite[Proposition~4.3]{DG}. The quotient $C$, on the other hand, has infinitely many
quadratic points.
For a quadratic field $K$, Doyle \cite[Corollary~4.12 and
Theorem~4.13]{Doyle} excluded five-cycles when the Jacobian of $C$ still has rank
one over $K$. He also treated $\Q(\sqrt{-3})$, where the rank is one,
and $\Q(i)$, where it is two.
Whether a quadratic field $K$ can contain a five-cycle for
$c\in K\setminus\Q$ remains open here. This is part of the question
in \cite[p.~9]{HI} and \cite[p.~513]{DFK}.
See also \cite[Conjecture~1.4 and Appendix~A]{Small}.

One can instead fix $K$ and let the period vary. Zhang
\cite[Theorem~C]{Z26} shows that a uniform bound on the ranks
over $K$ of the Jacobians of the curves of marked periodic points
would bound the number of $K$-rational periodic points of $z^2+c$
uniformly in $c\in K$. For period five we use only the rank
over $\Q$ of the Jacobian of the quotient $C$.

Section~\ref{sec:curve} describes the six cycles and the map $\pi$.
Section~\ref{sec:sieve} forces reduction to the poles, and
Section~\ref{sec:local} rules out the resulting pairs and triples.
We finish the equality case in Section~\ref{sec:finish}.
Appendix~\ref{app:local} uses Theorem~\ref{thm:main} to show that
for each quadratic polynomial over $\Q$, the primes $p$ for which
there is no five-cycle over $\Q_p$ have natural density at least $1/3$.

\subsection*{Methodology}
The author's interest in period five dates to graduate school.
His thesis \cite[Theorem~2.3.4]{Pan} determines how conjugation acts
on four-cycles over quadratic fields for rational $c$. He selected
Wang and Zhang's conjecture and supplied the research notes.
He has thoroughly checked the manuscript and takes full responsibility
for its contents.

\smallskip\noindent\emph{AI assistance.}
OpenAI ChatGPT (including Codex, GPT-6) developed and tested the
argument in the notes. It proposed the exclusions in degrees three
and four and the density bound, then developed their proofs. It
reviewed the literature, checked references, wrote the code and
drafted the paper. Separate sessions compared proofs and recomputed
tables and examples.

\smallskip\noindent\emph{Computations and data.}
Python (SymPy \cite{SymPy} and NumPy \cite{NumPy}) and Magma
\cite{Magma} checked the identities, factorizations, divisor
calculations and local expansions in Sections~2--5. No formal proof
assistant was used. The code, inputs, certificates and reproduction
instructions are available on Zenodo in \texttt{Five\_cycles\_code.zip},
version~1.0.0 (21 December 2026),
\mbox{\url{https://doi.org/10.5281/zenodo.25491971}}.

\section{Cycles and their fields of definition}\label{sec:curve}

Fix $c\in\Q$. We associate to a point of degree two, three or
four a rational divisor on a curve $C$ of genus two. To find its
degree we count the cycles above $c$ and determine how a Galois
orbit meets them. Write $f_c^{\circ j}$ for the
$j$th iterate, with $f_c^{\circ0}$ the identity.

\subsection{The six cycles}
The fifth dynatomic polynomial is the monic polynomial of degree $30$
\[
 \Phi(z,c)=\frac{f_c^{\circ5}(z)-z}{f_c(z)-z}\in\Z[c,z].
\]
The congruence $f_c(z)\equiv z\bmod (f_c(z)-z)$ shows that
the division is exact. To evaluate the quotient at a fixed point
$\alpha$, write the numerator as the sum of
$f_c^{\circ j}(f_c(z))-f_c^{\circ j}(z)$ for $0\le j\le4$.
After division by $f_c(z)-z$ each summand evaluates to
$(f_c^{\circ j})'(\alpha)=(2\alpha)^j$, giving
$\Phi(\alpha,c)=\sum_{j=0}^4(2\alpha)^j$.
Vanishing would make $2\alpha$ a primitive fifth root of unity, of
degree four over $\Q$, whereas $\alpha^2-\alpha+c=0$. Thus for
rational $c$ every geometric root has exact period five.

Krumm \cite[proof of Theorem~4.15]{K} factors the discriminant
of $\Phi$ in $z$ as a nonzero constant times a quartic in $c$
to the fourth power and an irreducible polynomial of degree eleven
to the fifth power. The quartic $256c^4+64c^3+16c^2-36c+31$
reduces to $c^4+c^3+c^2+1$ modulo $3$. Its leading coefficient
is a unit and it has no root in $\F_3$, hence no rational root.
Thus there are thirty distinct roots of $\Phi$ at every rational
parameter, forming six cycles.

Let $G$ be the Galois group over $\Q$ of the splitting field of
$\Phi(z,c)$. It permutes these cycles because it commutes with $f_c$.
The stabilizer of a cycle acts on its five points by rotations.

\begin{lemma}\label{lem:orbits}
Suppose the orbit of a cycle has size $m$. If its stabilizer acts
nontrivially on it, the $5m$ points of the cycles in this orbit form
one $G$-orbit. Otherwise they form five $G$-orbits of size $m$,
each meeting every cycle once.
\end{lemma}
\begin{proof}
The rotation group has prime order five. A nontrivial subgroup
therefore acts transitively. In the other case no two distinct points
on the original cycle are conjugate, and each is carried to exactly
one point on every cycle of the orbit.
\end{proof}

For instance, conjugation can interchange opposite points of a
four-cycle \cite[Theorem~2.3.4]{Pan}, but a five-cycle has no
half-turn. The quadratic case of Lemma~\ref{lem:orbits} is the
period-five argument of Wang and Zhang \cite[Theorem~1.2]{WZ}.
In general the degree $d$ of a point is the size of its $G$-orbit,
whether or not the field it generates is normal. If $d<5$, only
the second case of the lemma is possible, with $m=d$. We obtain
$d$ conjugate cycles and five distinct irreducible factors of
degree $d$ in $\Phi(z,c)$.

\subsection{Forgetting the starting point}
Marking a cycle means choosing its starting point. The smooth
projective curve of marked cycles is obtained from
$\Phi(z,c)=0$. Its quotient $C$ by $(z,c)\mapsto(f_c(z),c)$ records
the cycle without a choice of starting point \cite[\S\S2--4]{FPS}.
At a rational parameter, simplicity of the roots shows that all
thirty affine points are smooth. The geometric fibres of the quotient
by a finite group are its orbits, so the six cycles give six distinct
points of $C$. The plane curve in $c$ and the sum of the five points in a
cycle has a node over $c=-4/3$. The two branches remain distinct on
the smooth quotient.

In the coordinates of Flynn, Poonen and Schaefer \cite[equation~(3) and \S4]{FPS} the curve and
the function $\pi$ recording the parameter are
\begin{align*}
 C:\quad y^2=F(x)&=x^6+8x^5+22x^4+22x^3+5x^2+6x+1,\\
 \pi&=\frac{h(x)+g(x)y}{8x^2(x+3)^2},\\
 h(x)&=-9-24x-95x^2-104x^3-46x^4-10x^5-x^6,\\
 g(x)&=-9+3x+6x^2+x^3.
\end{align*}
The birational identification extends to an isomorphism of smooth
projective curves. The six points therefore have the same value $c$
under $\pi$, even at exceptional coordinates of the plane model.
As the construction is defined over $\Q$, a $G$-invariant set of
cycles yields a rational effective divisor on $C$, namely the sum of
the corresponding points. For degrees two and three we take all
the conjugate cycles. In degree four the four conjugate cycles
leave two others, which Galois must permute. We take this
complementary pair.

Write $d$ for the degree of the original point and $t$ for the
degree of the chosen divisor. The prime $p$ at which we shall
study that divisor depends only on $t$, as follows.
\[
\begin{array}{cclc}
\toprule
d & t & \text{Cycles used} & p \\ \midrule
2 & 2 & \text{conjugate pair} & 23 \\
3 & 3 & \text{conjugate triple} & 17 \\
4 & 2 & \text{complementary pair} & 23 \\ \bottomrule
\end{array}
\]
Section~\ref{sec:sieve} will force all $t$ points to reduce to poles
at this prime. The auxiliary prime $5$ enters only in degree two.

\subsection{The exceptional branches of the parameter map}
Write $I_\pm$ for the points where $y/x^3$ tends to $\pm1$, and put
\[
 A=(0,1),\qquad B=(-3,-1),\qquad I=I_-.
\]
At each of $5,17,23$ the curve has good reduction since
$\operatorname{disc}(F)=2^{12}\cdot3701$ and both infinity branches
are smooth. At $A,B$ the numerator of $\pi$ is $-18$. At infinity use
$s=1/x$, $Y=s^3y$, and multiply numerator and denominator by $s^6$.
The numerator then has constant term $-1+Y(0)$ and the denominator
is $8s^2(1+3s)^2$. Thus $A,B,I$ are double poles on all three reductions.

On the other three branches, obtained by changing the sign
of $y$ or $Y$, we must cancel before reducing. Multiplication by $h-gy$ gives the second formula of
Flynn, Poonen and Schaefer \cite[\S4]{FPS},
\[
 \pi=\frac{64+110x+325x^2+452x^3+271x^4+74x^5+8x^6}
 {2(h-gy)}.
\]
The denominator is $-36$ at $(0,-1)$ and $(-3,1)$, and has constant
term $-4$ after multiplication by $s^6$ at $I_+$. Each is a unit at
all three primes. The respective values are $-16/9,-64/9,-2$. These charts
give a morphism to the projective line over each local ring, using
$1/\pi$ at a pole. In particular reduction commutes with $\pi$ and
its degree is six on each fibre of the model, by the pole divisor.

\section{Forcing reduction to the poles}\label{sec:sieve}

Suppose a point of exact period five has degree $d\in\{2,3,4\}$.
For the prime $p$ chosen in Section~\ref{sec:curve}, we shall prove
that $v_p(c)<0$. By the description of $\pi$ above, all points
of the corresponding divisor then reduce to poles. Counting factors
over the residue field suffices except when $d=2$ and
$c\equiv-2\pmod{23}$. In that case we compare the reductions of a
divisor class at $5$ and $23$.

\subsection{Small factors after reduction}
For $a\in\F_p$ let $B_{p,d}(a)$ be the sum of the degrees, with
multiplicity, of all irreducible factors of $\Phi(z,a)$ of degree
at most $d$ over $\F_p$. Normalize $v_p$ by $v_p(p)=1$.
If $v_p(c)\ge0$, the five monic factors of degree $d$ from
Lemma~\ref{lem:orbits} have integral coefficients at $p$, since
their roots are integral by monicity of $\Phi$. By monic division
their product divides $\Phi$ over $\Z_p$. Its reduction still has
degree $5d$, and every irreducible factor of that reduction has
degree at most $d$. Thus
\[
                            B_{p,d}(\bar c)\ge5d,
\]
even if factors split or distinct roots coalesce.

\begin{table}[ht]
\centering
\caption{Nonzero sums $B_{p,d}(a)$ for a point of degree $d$ and a
divisor of degree $t$. Compare the second entry of each pair with $5d$.}\label{tab:mass}
\begin{tabular}{@{}rrrlr@{}}\toprule
$d$ & $t$ & $p$ & $(a,B_{p,d}(a))$ & $5d$\\\midrule
2&2&5&$(4,5)$ &10\\
2&2&23&$(6,5),(8,5),(13,5),(21,15)$ &10\\
3&3&17&$(6,5),(13,10)$ &15\\
4&2&23&$(6,5),(8,5),(11,15),(13,5),(21,15)$ &20\\
\bottomrule\end{tabular}
\end{table}

To compute Table~\ref{tab:mass}, for each $a$ start
with $Z=z$, replace $Z$ by $Z^2+a$ five times and set
$W=(Z-z)/(z^2-z+a)$. For $j=1,\ldots,d$ in turn,
divide the current polynomial $W$ repeatedly by
$\gcd(W,z^{p^j}-z)$ until the gcd is constant. An irreducible
factor of degree $e$ divides $z^{p^j}-z$ precisely when $e\mid j$.
Thus at step $j$ we remove all copies of the factors of degree $j$,
and the final value of $30-\deg W$ is $B_{p,d}(a)$. For example
at $p=5$, $a=4$, the contribution is one linear factor of
multiplicity five.

In Table~\ref{tab:mass}, $t$ is the degree of the divisor chosen in
Section~\ref{sec:curve}. The last two rows give the claimed valuations for degrees three and
four. For degree two the first two rows give
\begin{equation}\label{eq:alternatives}
 v_5(c)<0,\qquad
 \bigl(v_{23}(c)<0\quad\text{or}\quad c\equiv-2\pmod{23}\bigr).
\end{equation}
We eliminate the second alternative by comparing reductions of a
single rational divisor class, a Mordell--Weil sieve \cite{BS} in the setting of pairs
\cite[\S2.4]{Box}.

\subsection{Comparing degree-zero classes}
Write $P,Q$ for the two points of $C$ corresponding to the
conjugate cycles in degree two. Let $J$ be the Jacobian of $C$.
Subtract the divisor $H=I_++I_-$
to form the rational class $E=[P+Q-H]$, and put $D=[I_+-I_-]$.
The group $J(\Q)$ is infinite cyclic \cite[Theorem~3]{FPS}.
By Table~\ref{tab:counts}, the reductions of $D$ at $5$ and $23$
have orders $41$ and $82$. We can therefore compare the coefficient
of $D$ in the two groups after mapping each group onto its subgroup of order $41$.

\begin{table}[ht]
\caption{Point counts and the order of $D=[I_+-I_-]$. The last
two columns give the orders used to compute the multipliers
in \eqref{eq:projection}.}\label{tab:counts}
\centering
\begin{tabular}{@{}rrrrr@{}}
\toprule
$p$ & $\#C(\F_p)$ & $\#C(\F_{p^2})$ & $\#J(\F_p)$ & $\ord(D\bmod p)$\\
\midrule
$5$ & $7$ & $43$ & $41$ & $41$ \\
$23$ & $21$ & $589$ & $492$ & $82$ \\
\bottomrule
\end{tabular}
\end{table}

To recover the fourth column, count unordered pairs of
$\F_p$-points with repetition and add the conjugate pairs defined
over $\F_{p^2}$. This gives
$(\#C(\F_p)^2+\#C(\F_{p^2}))/2$ rational effective divisors of degree two. By Riemann--Roch each degree-two
class has one such representative except the canonical class of $H$,
which has $p+1$. Subtracting $p$ therefore gives the fourth column.

Write $D=kG_0$ and $E=eG_0$ for a generator $G_0$ of $J(\Q)$.
Since $D$ has order $41$ in a group of order $41$ at $5$,
we have $41\nmid k$. Put $\lambda=e/k$ in $\F_{41}$ and
$m_p=\#J(\F_p)/41$ for $p=5,23$. Then
\begin{equation}\label{eq:projection}
 m_p E=\lambda\,m_p D\quad\text{in }J(\F_p),\qquad m_5=1,\quad m_{23}=12.
\end{equation}
The equality follows on multiplying $E=eG_0$ and $D=kG_0$ by
$m_p$, since $41m_pG_0=0$ after reduction. In both groups $m_pD$
has order $41$, so either reduction determines $\lambda$ without
knowledge of the index of $\Z D$ in $J(\Q)$.

\subsection{A test for principal divisors}
Let $R+S$ be a Frobenius-invariant pair in the special fibre,
allowing repetition and points at infinity. We use the test below
only for pairs whose finite points all have nonzero $y$-coordinate.
To test whether $m_p[R+S-H]=nD$, seek a nonzero function with divisor
\[
 m_p(R+S)-(m_p+n)I_+-(m_p-n)I_- .
\]
First combine terms at infinity. Write $r_+,r_-$ for the allowed pole
orders at $I_+,I_-$, where a negative bound requires a zero.
The function is regular on the smooth affine curve, so it is
$b_0(x)+b_1(x)y$. For $N=\max(r_+,r_-)$ the degree bounds are $N,N-3$,
respectively, since a higher leading term cannot cancel at both
infinities. A negative degree bound means the polynomial is zero.

At a finite zero $R$, expand $y$ in $x-x(R)$ as the square root of
$F$ with the given constant term. For a repeated zero add the two
orders. At infinity expand $Y$ as the square root of $s^6F(1/s)$
with constant term $1$ or $-1$. All these expansions have nonzero
constant term. Equate to zero the coefficients below the required
orders. For the quadratic pair below split each condition into
its two components in a basis of $\F_{23^2}$ over $\F_{23}$. A nonzero solution suffices, since the difference between its
divisor and the prescribed divisor is effective of degree zero.
The same test for $n(I_--I_+)$, taking the least positive divisor
$n$ of $\#J(\F_p)$ that works, gives the last column of the table.
For \eqref{eq:projection} use $n\equiv m_p\lambda\bmod\ord(D\bmod p)$.

\subsection{The two sets of residues}
For $p=5,23$ choose an embedding of $\overline{\Q}$ into
$\overline{\Q}_p$. The reductions of the individual points depend
on this choice only up to permutation, since $P+Q$ is rational.
By \eqref{eq:alternatives} both points reduce into $\{A,B,I\}$ at $5$.
Using $2R$ in place of $P+Q$ in \eqref{eq:projection} gives coefficients
$34,30,40$ for $R=A,B,I$, respectively. For the pair $R+S$ the
coefficient is the average of those for $2R$ and $2S$ in
$\F_{41}$ when $R,S$ are rational over the residue field. This
follows by adding the two instances of \eqref{eq:projection} and
using $[2R-H]+[2S-H]=2[R+S-H]$. For example, $A+B$ gives $32$. The six possibilities give
\begin{equation}\label{eq:five}
 \lambda\in\{30,32,34,35,37,40\}.
\end{equation}

Suppose now that $c\equiv-2\bmod 23$. The fibre of $\pi$ at this
value consists of the four rational points
\[
 (14,5),\quad (-1,4),\quad (-3,1),\quad I_+
\]
and the conjugate pair given by $x^2+4x+8=0$, $y=12x+22$.
Substitution verifies these six distinct points, which exhaust the
degree. In particular $-64/9\equiv-2\bmod 23$ accounts for $(-3,1)$.
The reduced divisor is fixed by Frobenius. Hence it is one of the ten
pairs of rational points with repetitions, or the conjugate pair.
The four doubles in the displayed order give $3,4,11,1$ and the
conjugate pair gives $33$. Averaging as before yields
\[
 \lambda\in\{1,2,3,4,6,7,11,23,24,28,33\}.
\]
This contradicts \eqref{eq:five}. We conclude that $v_{23}(c)<0$.

\section{Pairs and triples near the poles}\label{sec:local}

Section~\ref{sec:sieve} puts each point of the divisor in a residue
disc about a pole, that is, among the points reducing to that pole.
We use the rank of $J(\Q)$ to put the sum of their integrals on a
line. The common parameter will force the first nonzero term of
this sum off the line. We use the rationality of the divisor and of the common parameter,
allowing the individual points to lie in different fields.

\begin{lemma}\label{lem:local}
Let $(p,t)=(23,2)$ or $(17,3)$. There are no $t$ distinct points
$P_1,\dots,P_t$ of $C(\overline{\Q})$ whose sum as a divisor is
rational and whose common parameter $c\in\Q$ satisfies $v_p(c)<0$.
\end{lemma}

For comparison, the rank condition in Siksek's criterion for isolating
a rational effective divisor of degree $t$ on a curve of genus $g$
is $\operatorname{rank}J(\Q)\le g-t$ \cite[p.~211, (I)]{S}.
Here $g=2$ and the rank is one. The common parameter supplies
the additional equations. For other uses of higher terms of integrals
to study divisors see Box, Gajovi\'c and Goodman
\cite[Theorem~2.24]{BGG}.

\begin{proof}
Fix an embedding of $\overline{\Q}$ into $\overline{\Q}_p$.
Work in a finite extension $T$ of $\Q_p$ containing the coordinates
of all the points. Let $\mathfrak m$ be the maximal ideal of its
integers and $v$ the extension of $v_p$. Each $P_i$ reduces to
a pole $U_i\in\{A,B,I\}$. Subtract the poles to form the class
\[
              E'=\sum_{i=1}^t[P_i-U_i].
\]
This class belongs to $J(\Q)$, since the original divisor is rational
and each pole is rational. It reduces to zero. The relevant rank is therefore the rank over
$\Q$.

\smallskip\noindent\emph{The line of logarithms.}
To compare such classes we use the logarithm of the Jacobian on
the kernel of reduction. We take coordinates dual to the regular
differentials
\[
 \omega=(\dd x/y,\ x\,\dd x/y).
\]
On $T$-points the logarithm is the additive map from this kernel to $T^2$
obtained by integrating the invariant differentials on $J$ from the
identity. Under the map $R\mapsto[R-U]$ these differentials pull
back to $\omega$. For $R$ in the residue disc of $U$ this gives
\[
 \log[R-U]=\int_U^R\omega
 =\sum_{j\ge1}\frac{b_{j-1}}j \tau(R)^j,\qquad
 \omega=\sum_{i\ge0}b_i \tau^i\,\dd\tau,
\]
where $\tau$ is an integral local coordinate vanishing at $U$ and $b_i\in\Z_p^2$.
For the pairing and pullback see \cite[Proposition~2.1 and (4)]{S}.
Here we integrate the differential expansion of Siksek
\cite[p.~216, (5)]{S} term by term.

To control the denominators in this expansion, let $\mathcal J$
be the smooth integral Jacobian
over $\Z_p$. Near $(A,B)$ the map $(R,S)\mapsto[R-A]+[S-B]$ gives formal
coordinates $x(R)$ and $x(S)+3$ at zero. Indeed, modulo $p$ its differential in the
basis dual to $\omega$ on the special fibre has columns $(1,0)$
and $(-1,3)$, with determinant $3$, a unit. The formal inverse
function theorem applies, and the pullbacks are the sums of the
corresponding integral differentials from the two factors.
In formal coordinates the primitives with zero constant term are
additive because the addition law pulls each invariant form back to
the sum of its two pullbacks. The resulting series converge in the
maximal ideal since integration in degree $j$ loses at most $v_p(j)$.
The same identity therefore holds after extension to $T$.
We will compute a logarithm modulo $p^2$. The logarithm maps
the kernel of $\mathcal J(\Z_p)\to\mathcal J(\Z/p^2\Z)$ into
$p^2\Z_p^2$. Indeed, integrating along the line from zero to a
point with formal coordinates in $p^2\Z_p^2$ gives valuation at
least $2j-v_p(j)\ge2$ for a term of degree $j$.

To determine the line it suffices to find one rational class
in the kernel with nonzero logarithm.
For $p=17,23$, respectively, put $n_p=345,82$. We claim that
$n_pD$ is in the kernel of reduction and that
\begin{equation}\label{eq:line}
 L_p=p^{-1}\log(n_pD),\qquad
 L_{17}\equiv(10,15)\pmod {17},\qquad L_{23}\equiv(18,22)\pmod {23}.
\end{equation}
Since $J(\Q)$ is infinite cyclic and $n_pD\ne0$, there is an integral
relation between $E'$ and $n_pD$ with nonzero coefficient of $E'$.
Taking logarithms in this relation makes the two vectors
proportional, so
\begin{equation}\label{eq:det}
                           \det(L_p,\log E')=0 .
\end{equation}

\smallskip\noindent\emph{Computing the line.}
To verify \eqref{eq:line}, use the independent directions at $A$ and $B$
just described. Translation by $[A+B-H]$ allows us to compute
the logarithm by two separate one-variable integrations. Indeed,
if we represent the translated class by $R_A+R_B-H$, subtracting
$[A+B-H]$ leaves $[R_A-A]+[R_B-B]$. The two summands can be
integrated in the discs at $A$ and $B$, respectively. The
class $n_pD+[A+B-H]$ is represented modulo $p^2$ by $R_A+R_B-H$,
with $R_A,R_B$ as in Table~\ref{tab:lift}. The third column gives the ordinate as a function of $x$.

\begin{table}[ht]
\centering
\caption{Representatives $[R_A+R_B-H]$ of $n_pD+[A+B-H]$ modulo $p^2$.
The abscissas are the roots of the polynomial in the second column.}\label{tab:lift}
\begin{tabular}{@{}rllcc@{}}
\toprule
$p$ & polynomial & $y$ & $R_A$ & $R_B$\\\midrule
17 & $x^2+241x+102$ & $199x+18$ & $(255,188)$ & $(82,152)$\\
23 & $x^2+486x+368$ & $522x+185$ & $(230,162)$ & $(342,436)$\\
\bottomrule
\end{tabular}
\end{table}

We can obtain the representatives by the principal-divisor test of
Section~\ref{sec:sieve}, now over $\Z/p^2\Z$. Write $n=n_p$ and
let $A^*,B^*$ be the
images of $A,B$ under $(x,y)\mapsto(x,-y)$. Adding the divisor of $x(x+3)$ to
$R_A+R_B-A-B-n(I_+-I_-)$ gives
\[
                   R_A+R_B+A^*+B^*-(n+2)I_++(n-2)I_-.
\]
For this divisor take $b_0(x)+b_1(x)y$ with degree bounds
$n+2,n-1$. Impose zeros at $A^*,B^*$
and zero coefficients at $I_-$ in orders $-n-2$ through $n-3$.
These are $2n+2$ linear conditions on $2n+3$ coefficients.
Elimination modulo $p^2$ with unit pivots and the free coefficient
set to one gives a solution which also vanishes at $R_A$ and $R_B$.
It suffices to check the linear conditions, the two additional
vanishings and the nonzero reduction of the coefficient vector.

Put $\Lambda=\Z/p^2\Z$ and $h_0=b_0+b_1y$. On the special
fibre the four distinct finite zeros and the zero of order at
least $n-2$ at $I_-$ exhaust the pole bound $n+2$ at $I_+$.
Thus the four zeros are simple and both bounds at infinity are
attained.

We check that the displayed divisor is principal over $\Lambda$
itself. At each finite section $W=R_A,R_B,A^*,B^*$, the function
$x-x(W)$ cuts out $W$ locally since $2y(W)$ is a unit.
As $h_0(W)=0$ in $\Lambda$, this local equation divides $h_0$,
and the quotient is a unit by simplicity modulo $p$. At $I_+$
and $I_-$ the imposed bounds make $s^{n+2}h_0$ and $s^{2-n}h_0$,
respectively, regular. Their reductions have nonzero constant
terms, so both are units. Elsewhere $h_0$ is a unit by reduction.
These local equations give the asserted equality of Cartier
divisors on the smooth model over $\Lambda$. Dividing $h_0$ by
$x(x+3)$ and passing to divisor classes gives
\[
                 [R_A+R_B-A-B]=n_pD\quad\text{in }\mathcal J(\Lambda).
\]
In particular $n_pD$ reduces to zero.

By the precision estimate above, we may take any lifts of the two smooth
points in the table and compute the logarithm modulo $p^2$.
Write $x(R_A)=p\rho_A$ and $x(R_B)+3=p\rho_B$ modulo $p^2$.
Terms of degree $j\ge2$ in the two integrals have valuation at least
$j-v_p(j)\ge2$. The constant differential coefficients at $A,B$
give
\[
             L_p\equiv \rho_A(1,0)+\rho_B(-1,3)\pmod p.
\]
The pairs $(\rho_A,\rho_B)=(15,5)$ at $17$ and $(10,15)$ at $23$ give
\eqref{eq:line}.

\smallskip\noindent\emph{The common coordinate.}
At $A,B,I$ use $s=x,x+3,1/x$, respectively. At each pole we have
$-1/\pi=4s^2(1+O(s))$ over $\Z_p$. Since $2$ is a unit, taking
the square root with prescribed leading term and then inverting the
series gives an integral coordinate $q_U$ at each pole $U$, with
\[
 q_U^2=-1/\pi,\qquad q_U=2s+O(s^2).
\]
The inverse series converges on $\mathfrak m$, so this coordinate
separates points in the disc. For coordinates adapted to ramification
in this way, see Box, Gajovi\'c and Goodman
\cite[Lemma~2.16 and Example~4.3]{BGG}. Here we use the same
function $-1/\pi$ at all three poles. Put $q=q_{U_1}(P_1)$. Since each $q_{U_i}(P_i)$ has square
$-1/c$, we have $q_{U_i}(P_i)=\epsilon_i q$ with
$\epsilon_i\in\{1,-1\}$.
Thus at most two of the points lie in any one disc, and a pair
in the same disc has opposite signs. In particular
\[
                         v(q)=-v_p(c)/2\ge1/2 .
\]
This bound uses only the rationality of $c$ and is independent
of the ramification of $T$. For a quadratic conjugate pair it covers
split, inert and ramified primes alike. At an inert or ramified prime the
nontrivial automorphism of the quadratic completion fixes the
reduced pole, so both points approach
the same pole.

Writing $q$ locally for the variable $q_U$, we have
\[
 s=q/2+\beta_Uq^2+O(q^3),\qquad
 \frac{\omega}{\dd q}=\frac{u_U}{2}+\frac{w_U}{4}q+O(q^2).
\]
Table~\ref{tab:jets} gives the coefficients at the three poles.

\begin{table}[ht]
\caption{Local expansions at the poles. The coefficients of $q_U$ and
$q_U^2$ in the integral are $u_U/2$ and $w_U/8$, respectively.}\label{tab:jets}
\centering
\renewcommand{\arraystretch}{1.28}
\begin{tabular}{@{}cccc@{}}
\toprule
$U$ & $\beta_U$ & $u_U$ & $w_U$\\
\midrule
$A$ & $\frac{1}{4}$ & $\left( 1, \  0\right)$ & $\left( -1, \  1\right)$ \\
$B$ & $- \frac{3}{2}$ & $\left( -1, \  3\right)$ & $\left( 0, \  -1\right)$ \\
$I$ & $\frac{1}{2}$ & $\left( 0, \  1\right)$ & $\left( 1, \  0\right)$ \\
\bottomrule
\end{tabular}
\end{table}

For instance at $A$ one has $y=1+3s+O(s^2)$ and
$q=2s-2s^2+O(s^3)$. Thus $\dd x/y$ begins with
$(1/2-q/4)\dd q$. At $B$ and $I$ the coefficients of $s^2$ in $q$
are $12$ and $-4$, respectively. At $I$ the forms in the $s$-chart
are $(-s,-1)\dd s/Y$ with $Y(0)=-1$.

Integrating, the contribution of $P_i$ to $\log E'$ is
\[
             \epsilon_i u_{U_i}q/2+w_{U_i}q^2/8+\cdots .
\]
For two points in the same disc the opposite signs cancel the
linear terms and the quadratic terms add. If a third point is
present its linear term remains. Accordingly we divide the sum by
$q^b$, with $b=2$ if $t=2$ and both points lie in one disc, and $b=1$ otherwise.

\smallskip\noindent\emph{The higher terms.}
Integration introduces at most a denominator $j$ in degree $j$.
After division by $q^b$ each term of degree $j>b$ therefore has
valuation at least
\[
 (j-b)v(q)-v_p(j)\ \ge\ \frac{j-b}{2}-v_p(j)\ >\ 0 .
\]
For $p\nmid j$ the last inequality follows from $j>b$.
If $a=v_p(j)>0$, then $j\ge17^a\ge1+16a>2a+b$.
The bound tends to infinity since $v_p(j)\le\log_p j$.
Thus the entire tail vanishes modulo $\mathfrak m$, irrespective
of ramification. In reducing \eqref{eq:det} after division by
$q^b$, we need only the leading coefficient, which lies in the
prime field.

\smallskip\noindent\emph{Pairs at $23$.}
After division by the leading power of $q$, we drop the unit
factor $1/4$ or $1/2$ in testing the determinant.
If the poles coincide, the linear terms cancel and the quadratic
term is $w_Uq^2/4$. The determinants of $(18,22)$ against
$w_A,w_B,w_I$ are $17,5,1$ modulo $23$. For different poles
the first term is $(u_U\pm u_V)q/2$ up to sign. For the pairs
$AB,AI,BI$, the determinants against $u_U\pm u_V$, with the plus
sign first, are respectively
\[
                      (8,17),\qquad(19,6),\qquad(2,12)
                      \pmod {23}.
\]
Every determinant is nonzero, contradicting \eqref{eq:det}.

\smallskip\noindent\emph{Triples at $17$.}
The determinants of $(10,15)$ against $u_A,u_B,u_I$ are
$2,11,10$ modulo $17$. If two points approach the same pole,
their linear terms cancel, leaving the nonzero contribution of
the third point. Otherwise all three poles occur. Up to a common
sign the possible determinants after division by $q/2$ are
\[
                    2\pm11\pm10\equiv6,3,1,15\pmod{17}.
\]
Again none vanishes, contradicting \eqref{eq:det}.
\end{proof}

\section{The degree threshold}\label{sec:finish}

The valuation test and Lemma~\ref{lem:local} give the lower
bound. For equality we must still rule out an orbit of five
different cycles, since a point of degree five need not, on
group-theoretic grounds alone, lie on a stable cycle.

\begin{proof}[Proof of Theorem~\ref{thm:main}]
Flynn, Poonen and Schaefer exclude degree one \cite[Theorem~1]{FPS}. In degrees two and
three the conjugate cycles supply a rational divisor of two and
three distinct points, respectively. In degree four the two remaining
cycles supply such a pair. Section~\ref{sec:sieve} forces the common
parameter to have negative valuation at $23$ for either pair and at
$17$ for the triple. Lemma~\ref{lem:local} excludes all three cases.

For a point of degree five, Lemma~\ref{lem:orbits} gives two
possibilities. Its cycle is Galois-stable, or the orbit of its cycle
has size five. In the latter case the sixth cycle is Galois-stable.
In either case there is a rational point on $C$ above $c$.
Flynn, Poonen and Schaefer \cite[Theorem~6 and Table~2]{FPS}
show that the only rational points of
$C$ are the three poles and their hyperelliptic conjugates. The
three finite parameters are distinct, so each has exactly one
stable cycle. Each such cycle gives an irreducible quintic since
there is no rational point of period five.

Flynn, Poonen and Schaefer already record the uniqueness of the
quintic factor \cite[discussion following Table~2]{FPS}. See also
\cite[Table~1]{K}. For a short verification, reduce $\Phi$ at the
primes in the second row below. Each reduction is squarefree. Recording the
degrees removed at each step of the procedure in
Section~\ref{sec:sieve} until the polynomial is constant gives
\[
\begin{array}{@{}lccc@{}}
 \toprule
 c&-2&-16/9&-64/9\\
 p&7&11&53\\ \midrule
 \text{Factor degrees}&5,10,15&5,25&5,25\\
 \bottomrule
\end{array}
\]
A monic quintic factor retains degree five after reduction. In
each column the only way to obtain degree five is to take the
unique factor of that degree. Squarefreeness therefore rules out a
second quintic over $\Q$, accounting for all fifteen points.
\end{proof}

In particular, for a quadratic polynomial over $\Q$, no point in a
number field of degree at most four can eventually enter a five-cycle,
since every subsequent iterate remains in the field.

\appendix
\section{Primes without a local five-cycle}\label{app:local}

We apply Theorem~\ref{thm:main} to the action of Galois on the six
cycles. Chebotarev's theorem converts the density question into a
count of elements fixing none of the thirty points.

Krumm \cite[Theorems~4.12 and~4.15]{K} proved that the primes
without a local five-cycle have positive density outside a finite
set of rational parameters, and for all parameters subject to a
rational-point count on a curve of genus eleven. His later lower
bound exceeds $0.81$ outside a finite set \cite[Theorem~1.5]{KF}.
Here we give a uniform bound, including the exceptional parameters.
In particular this proves the period-five case of
\cite[Conjecture~5.1]{K} and \cite[Conjecture~1.1]{KF}.

\begin{corollary}\label{cor:local}
For every quadratic polynomial over $\Q$, the primes $p$ for which
there is no point of exact period five over $\Q_p$ have natural
density at least $1/3$ among the primes.
\end{corollary}

We need a count for permutations of six letters. A permutation that
fixes no letter is called a derangement.

\begin{lemma}\label{lem:six}
At least one third of the elements of any transitive subgroup
$\Gamma$ of $S_6$ are derangements.
\end{lemma}
\begin{proof}
Let $X$ count the fixed letters of a uniformly chosen element.
By Burnside's lemma $\mathbb E X=1$, so
$\Pr(X=0)=\mathbb E\max(X-1,0)$. We count ordered pairs of distinct letters and, in the triply
transitive case, ordered triples as well.
If $\Gamma$ is not doubly transitive, the action on ordered pairs
of distinct letters has at least two orbits. Applying Burnside's
lemma to these pairs and using
$X(X-1)\le6\max(X-1,0)$ gives
\[
         2\le\mathbb E[X(X-1)]\le6\Pr(X=0).
\]
If $\Gamma$ is triply transitive, the actions on ordered pairs and
triples of distinct letters are transitive. Applying Burnside's
lemma to each and truncating inclusion--exclusion after triples gives
\[
        \Pr(X=0)\ge1-\mathbb E X+\mathbb E\binom X2-
                        \mathbb E\binom X3=1/3 .
\]

Suppose $\Gamma$ is doubly but not triply transitive. A point
stabilizer $H_0$ acts transitively but not doubly transitively on
the other five letters. Its number of Sylow $5$-subgroups is one
or six. In the latter case it contains all the $5$-cycles of $S_5$,
which generate $A_5$ by simplicity. This contradicts the failure of
double transitivity on the five letters. Hence $H_0$ is contained
in the normalizer of a $5$-cycle subgroup. Labelling the letters by
$\F_5$ identifies this normalizer with the affine group
$x\mapsto ax+b$, $a\ne0$, of order $20$. The full affine group is
doubly transitive, so $|H_0|$ is $5$ or $10$.

If $|\Gamma|=30$, neither a Sylow $5$-subgroup nor a Sylow
$3$-subgroup can be normal. Indeed, the orbits of a normal subgroup
form an invariant partition, and double transitivity rules out
any partition other than singletons or the whole set. A group of
order three or five cannot act transitively on six letters.
Sylow's theorems would then give six subgroups of order five and
ten of order three, requiring $24+20$ nonidentity elements.
Thus $|\Gamma|=60$. A nonidentity affine map fixes at most one
letter, so only the identity of $\Gamma$ fixes more than two.
Now $1=\mathbb E[X(X-1)]=2\Pr(X=2)+30/60$, giving
$\Pr(X=0)=1/4+5/60=1/3$.
\end{proof}

\begin{proof}[Proof of Corollary~\ref{cor:local}]
By the conjugacy in the introduction we may take $f_c$.
Section~\ref{sec:curve} identifies the points of period five with
the roots of $\Phi(z,c)$. For a prime $p$ unramified in its
splitting field, choose a prime above $p$ and a corresponding
embedding into $\overline{\Q}_p$. A root in $\Q_p$ exists if and only
if the decomposition group fixes some root. This group is generated
by the Frobenius element at the chosen prime. Thus
Chebotarev's theorem identifies the required density with the
proportion of elements of $G$ fixing no root.

Suppose first that each cycle stabilizer acts nontrivially on
its cycle. Each orbit of cycles gives a single transitive orbit
of roots by Lemma~\ref{lem:orbits}. The expected number of fixed
roots in this orbit is one. Fixing one root forces an element to
fix its whole cycle, so the probability of fixing any root there
is at most $1/5$. This is the counting argument behind Root's
bound for cycles modulo primes \cite[Theorem~1.2]{Root}.
There is at most one Galois-stable cycle by \cite[Table~2 and
Theorem~6]{FPS}. The remaining orbits each have size at least two,
so four orbits would require at least $1+2+2+2=7$ cycles.
There are at most three orbits of cycles and the proportion fixing no root is at least $1-3/5=2/5$.

Otherwise some cycle stabilizer acts trivially on its cycle.
The corresponding orbit of cycles has size $m$ equal to the
degree of each of its points. By Theorem~\ref{thm:main}, $m\ge5$,
and $m=5$ is impossible since every point of degree five lies on a
stable cycle. Thus $m=6$. The six cycles form one orbit and an
element fixes a root if and only if it fixes a cycle as a set.
Apply Lemma~\ref{lem:six} to the image of $G$ on the cycles.
Each element of the image has equally many preimages, proving the
claimed bound.
\end{proof}

\section*{Acknowledgements}
\noindent\textbf{Funding.} This work was supported by Mahidol University
International College.

\smallskip\noindent\textbf{Competing interests.} The author declares no
competing interests.

\begingroup
\urlstyle{same}
\bibliographystyle{amsplain}
\bibliography{references}
\endgroup
\end{document}